\documentclass[12pt]{amsart}
\usepackage{amsmath,amssymb,amsthm}
\usepackage[margin=1in]{geometry}
\usepackage{array}
\usepackage{xcolor}
\usepackage{tikz}
\usepackage[pagebackref]{hyperref}
\hypersetup{colorlinks=true}

\newtheorem{theorem}{Theorem}[section]
\newtheorem{lemma}[theorem]{Lemma}

\newtheorem{conjecture}[theorem]{Conjecture}
\theoremstyle{definition}
\newtheorem{definition}[theorem]{Definition}
\newtheorem{example}[theorem]{Example}

\numberwithin{equation}{section}
\newcommand{\Des}{\mathrm{Des}}
\newcommand{\Peak}{\mathrm{Pk}}
\newcommand{\Pin}{\mathrm{Pin}}
\newcommand{\pk}{\mathrm{pk}}
\newcommand{\Vale}{\mathrm{Vale}}
\newcommand{\ides}{\mathrm{ides}}
\newcommand{\des}{\mathrm{des}}
\newcommand{\SW}{\mathrm{SW}}

\newcommand{\M}{\mathcal{M}}
\newcommand{\h}{\mathsf{h}}
\newcommand{\T}{\mathcal{T}}
\newcommand{\Ss}{\mathfrak{S}}
\DeclareRobustCommand{\tdef}[1]{\textcolor{blue}{{\it{#1}}}}

\newcommand{\dtabs}[1]{%
  \begin{tikzpicture}[x=1.55em,y=-1.55em,line width=.55pt,line cap=rect,
      baseline={([yshift=-.5ex]current bounding box.center)}]
    \foreach \entries [count=\rowidx from 0] in {#1} {
      \foreach \entry [count=\colidx from 0] in \entries {
        \begin{scope}[shift={({\rowidx+\colidx},\rowidx)}]
          \draw (1,0) -- (1,1) -- (0,1);
          \ifnum\rowidx=0 \draw (0,0) -- (1,0);\fi
          \ifnum\colidx=0 \draw (0,0) -- (0,1);\fi
          \node[font=\small,inner sep=0pt,text height=.65em,text depth=0pt]
            at (.5,.5) {$\entry$};
        \end{scope}
      }
    }
    \path ([yshift=2pt]current bounding box.north)
          ([yshift=-2pt]current bounding box.south);
  \end{tikzpicture}%
}

\title[Combinatorics of $\gamma$-positivity of  inverse descent  polynomials]{Combinatorics of $\gamma$-positivity of  inverse descent  polynomials with fixed peaks}

\author[R. Ge]{Rongjian Ge}
\address[R. Ge]{Research Center for Mathematics and Interdisciplinary Sciences, Shandong University \& Frontiers Science Center for Nonlinear Expectations, Ministry of Education, Qingdao 266237, P.R. China}
\email{202417121@mail.sdu.edu.cn}

\author[Z. Lin]{Zhicong Lin}
\address[Z. Lin]{Research Center for Mathematics and Interdisciplinary Sciences, Shandong University \& Frontiers Science Center for Nonlinear Expectations, Ministry of Education, Qingdao 266237, P.R. China}
\email{linz@sdu.edu.cn}

\date{\today}

\begin{document}

\begin{abstract}
We provide group action proofs of two refinements of 
a conjecture of Gessel and Zhuang, which asserts that the inverse descent polynomials on permutations  with fixed number of peaks are $\gamma$-positive.
\end{abstract}


\maketitle

\section{Introduction}\label{sec:intro}

Let $\mathfrak{S}_n$ denote the set of permutations of $[n]:=\{1,2,\ldots,n\}$. For  $\pi=\pi_1\pi_2\cdots\pi_n\in\mathfrak{S}_n$, we say that an index $i\in[n-1]$ is a \tdef{descent} of $\pi$ if $\pi_i>\pi_{i+1}$. We write $\Des(\pi)$ for the set of descents of $\pi$ and  denote $\des(\pi):=|\Des(\pi)|$. We call $i\in[n-1]$ an \tdef{inverse descent} of $\pi$ if $i+1$ occurs to the left of $i$ in $\pi$, so that the inverse descents of $\pi$ are the descents of $\pi^{-1}$. The number of inverse descents of $\pi$ is $\ides(\pi)=\des(\pi^{-1})$. 
The classical \tdef{Eulerian polynomial} $A_n(t)$ can be interpreted as 
\[
A_n(t)=\sum_{\pi\in\mathfrak{S}_n}t^{\des(\pi)}=\sum_{\pi\in\mathfrak{S}_n}t^{\ides(\pi)}.
\]
 The reader is referred to~\cite[Chapter 1]{stanley} for the classical theory of Eulerian polynomials. 

A polynomial $f(t)\in\mathbb{R}[t]$ is called \tdef{$\gamma$-positive} if there exists  an integer $N\ge 0$ and nonnegative numbers $\gamma_k$ such that
\[
f(t)=\sum_{k=0}^{\lfloor N/2\rfloor}\gamma_k\,t^k(1+t)^{N-2k}.
\]
The numbers $\gamma_k$ are called the \tdef{$\gamma$-coefficients} of $f(t)$. 
Foata and Sch\"utzenberger \cite{fs70} proved that the Eulerian polynomials are $\gamma$-positive. An elegant group action proof was constructed  by Foata and Strehl \cite{fs}, which  implies that the $\gamma$-coefficients of Eulerian polynomials count  permutations with no double descents. 
Various interesting extensions of the $\gamma$-positivity of the Eulerian polynomials have been proved in the literature~\cite{branden,lin,lz,Pet}. 
The main objective of this paper is to present two refinements of 
a conjecture of Gessel and Zhuang~\cite{gz}, which asserts that the inverse descent polynomials on permutations  with fixed number of peaks is $\gamma$-positive.

Given a permutation $\pi\in\mathfrak{S}_n$, an index $2\leq i\leq n-1$ is called a \tdef{peak} of  $\pi$ if $\pi_{i-1}<\pi_i>\pi_{i+1}$. We write $\Peak(\pi)$ for the set of peaks of $\pi$ and $\pk(\pi):=|\Peak(\pi)|$ counts the number of peaks of $\pi$. Gessel and Zhuang introduced the \tdef{inverse descent polynomials}
$$
\hat A^{\ides}_{n,k}(t):=\sum_{\substack{\pi\in\mathfrak{S}_n\\ \pk(\pi)=k}} t^{\ides(\pi)}
$$
and made the following conjecture~\cite[Conjecture~7.2]{gz}.

\begin{conjecture}[Gessel and Zhuang]\label{conj:peak}
For $n\ge 1$ and $0\le k\le\lfloor(n-1)/2\rfloor$, the polynomial $\hat A^{\ides}_{n,k}(t)$ is $\gamma$-positive.
\end{conjecture}
Since $\sum\limits_{k=0}^{\lfloor(n-1)/2\rfloor}\hat A^{\ides}_{n,k}(t)=A_n(t)$,
 Conjecture~\ref{conj:peak} refines the $\gamma$-positivity of  Eulerian polynomials. 
Gessel and Zhuang~\cite[Conjecture~7.3]{gz} also stated a stronger version of Conjecture~\ref{conj:peak}, in which the number of peaks is replaced by the set of values at the peaks. Given a permutation $\pi\in\mathfrak{S}_n$, define the \tdef{pinnacle set} to be
\[
\Pin(\pi)=\{\pi_i: 2\le i\le n-1, \pi_{i-1}<\pi_i>\pi_{i+1}\}.
\]
 Given  $S\subseteq [n]$, define the polynomial $\hat{A}^{\ides}_{n,S}(t)$ by
\[
\hat A^{\ides}_{n,S}(t):=\sum_{\substack{\pi\in\mathfrak{S}_n\\ \Pin(\pi)=S}} t^{\ides(\pi)}.
\]

\begin{conjecture}[Gessel and Zhuang]\label{conj:pin}
For $n\ge 1$ and $S\subseteq[n]$, the polynomial $\hat{A}^{\ides}_{n,S}(t)$ is $\gamma$-positive.
\end{conjecture}

Since $|\Pin(\pi)|=\pk(\pi)$, this conjecture refines Conjecture~\ref{conj:peak}. Our first result is a further refinement\footnote{As we were preparing this paper, we learned that Tang and Yan~\cite{ty} independently established the $\gamma$-positivity of $\hat A^{\ides}_{n,S,T}(t)$ via its real-rootedness. } of Conjecture~\ref{conj:pin} using vale sets. 

Given a permutation $\pi\in\mathfrak{S}_n$ with the convention $\pi_0=\pi_{n+1}=+\infty$, an index $i\in[n]$ is called a \tdef{valley} of  $\pi$ if $\pi_{i-1}>\pi_i<\pi_{i+1}$. The \tdef{vale set} of $\pi$ is then defined as
\[
\Vale(\pi)=\{\pi_i: i\text{ is a valley of $\pi$}\}.
\]
For $S,T\subseteq[n]$, introduce
\[
\hat A^{\ides}_{n,S,T}(t):=\sum_{\substack{\pi\in\mathfrak{S}_n\\ \Pin(\pi)=S\atop \Vale(\pi)=T}} t^{\ides(\pi)}.
\]

\begin{theorem}\label{thm:pin}
For $n\ge 1$ and $S,T\subseteq[n]$, we have the following $\gamma$-positivity expansion
\begin{equation}\label{eq:pin}
\hat A^{\ides}_{n,S,T}(t)=\sum_{k=0}^{\lfloor (n-1)/2\rfloor}\hat\gamma_{n,S,T,k}t^{k}(1+t)^{n-1-2k},
\end{equation}
where $\hat\gamma_{n,S,T,k}$ counts  permutations $\pi\in\mathfrak{S}_n$ with $\Pin(\pi)=S$, $\Vale(\pi)=T$ and $\ides(\pi)=k$ such that, for every inverse descent $i$ of $\pi$, exactly one of $i$ and $i+1$ is a block peak of $\pi$.
\end{theorem}

Here  block peaks of a permutation  $\pi\in\mathfrak{S}_n$ are defined as follows.  For $1\le i<n$, consider the maximal blocks of consecutive entries  of $\pi$ that belong to $[i]$. If $i$ lies to the left (resp.,~right) of $i+1$, we write $i\prec_\pi i+1$ when the number of these blocks lying strictly to the left (resp.,~right) of $i$  is at least the number of them lying  to the right (resp.,~left) of $i+1$. Hereafter `strictly' means that the block containing  $i$ is excluded.   Otherwise, we say $i\succ_\pi i+1$. For instance, if $\pi=518462973$, then the blocks of letters from $[7]$, excluding the block containing $7$, are $51$ and $462$: none of them lies  to the right of $7$ and the block $51$ lies to the left of $8$, so $7\succ_\pi 8$.
An index $i\in\{2,\ldots,n-1\}$ is called a \tdef{block peak} of $\pi$ if $i-1\prec_\pi i\succ_\pi i+1$. Continuing with the running example, we have 
$$
1\prec_{\pi}2\prec_{\pi}3\succ_{\pi}4\prec_{\pi}5\succ_{\pi}6\prec_{\pi}7\succ_{\pi}8\succ_{\pi}9
$$
and so the block peaks of $\pi$ are $3,5$ and $7$. On the other hand, the inverse descents of $\pi$ are $3,4$ and $7$. Thus, $\pi$ is counted by  $\hat\gamma_{9,S,T,3}$ of Theorem~\ref{thm:pin} for $S=\{6,8,9\}$ and $T=\{1,2,3,4\}$. Theorem~\ref{thm:pin} will be proved by introducing a new group action on permutations.

Our second result provides  another refinement of Conjecture~\ref{conj:peak}, in which the positions of the peaks are prescribed. For $I\subseteq\{2,\ldots,n-1\}$, introduce 
\[
\widetilde A^{\ides}_{n,I}(t):=\sum_{\substack{\pi\in\mathfrak{S}_n\\ \Peak(\pi)=I}} t^{\ides(\pi)}.
\]

\begin{theorem}\label{thm:main}
For $n\ge 1$ and $I\subseteq\{2,\ldots,n-1\}$, there exist nonnegative integers $\tilde\gamma_{n,I,k}$ such that
\begin{equation}\label{eq:main}
\widetilde A^{\ides}_{n,I}(t)=\sum_{k=0}^{\lfloor (n-1)/2\rfloor}\tilde\gamma_{n,I,k}\,t^k(1+t)^{n-1-2k}.
\end{equation}
\end{theorem}
Theorem~\ref{thm:main} will be proved via the 
Sagan--Worley correspondence~\cite{sagan,worley} between permutations and a pair of shifted tableaux of common shape and a simple group action on these tableaux. This leads to an interpretation of $\tilde\gamma_{n,I,k}$ in terms of certain shifted tableaux. 

\medskip
{\bf The rest of this paper  is organized as follows.} Section~\ref{sec:pin} introduces a new group action on permutations, which gives a combinatorial proof of Theorem~\ref{thm:pin}.  Section~\ref{SW:action} first recalls the Sagan--Worley correspondence and then introduces a group  action  on shifted tableaux, leading to a combinatorial proof of Theorem~\ref{thm:main}.

\section{A group action fixing pinnacle and vale sets}\label{sec:pin}

This section aims to prove Theorem~\ref{thm:pin} by introducing a new group  action on permutations. 
Recall that for a word $w=w_1w_2\cdots w_m$ the \tdef{reversal} of $w$ is
\[
\mathrm{rev}(w)=w_mw_{m-1}\cdots w_1.
\]

\begin{definition}\label{def:rho}
Given a permutation $\pi\in\mathfrak{S}_n$ and an index $i\in[n]$, write
\[
\pi^{(i)}=A_0U_1A_1\cdots U_hA_h,
\]
where $U_1,\ldots,U_h$ are the maximal blocks of consecutive letters of $\pi$ that belong to $[i]$, and each of the blocks $A_0,\ldots,A_h$ consists of letters from $\{i+1,\ldots,n\}$ (only $A_0,A_h$ may be empty). The map $\rho_i$, called the \tdef{block reversal on the index $i$}, is defined by
\[
\rho_i(\pi)=A_0\,\mathrm{rev}(U_h)\,A_1\,\mathrm{rev}(U_{h-1})\cdots \mathrm{rev}(U_1)\,A_h.
\]
\end{definition}

\begin{example}\label{ex:rho}
Let $\pi=371482965\in\mathfrak{S}_9$. With blocks $U_s$ shown in blue and those of  $A_s$ in red:
\[
\pi^{(4)}=\textcolor{blue}{3}\,\textcolor{red}{7}\,\textcolor{blue}{14}\,\textcolor{red}{8}\,\textcolor{blue}{2}\,\textcolor{red}{965},
\]
so that
\[
\rho_4(\pi)=\textcolor{blue}{2}\,\textcolor{red}{7}\,\textcolor{blue}{41}\,\textcolor{red}{8}\,\textcolor{blue}{3}\,\textcolor{red}{965},
\]
in which the blocks $3$, $14$, $2$ appear in the reversed order $2$, $41$, $3$, each read backwards.
\end{example}

\begin{lemma}\label{lem:rho}
Each block reversal $\rho_i$ is an involution of $\mathfrak{S}_n$ that preserves $\Pin$ and $\Vale$, and $\rho_i\rho_j=\rho_j\rho_i$ for all $i,j$.
\end{lemma}

\begin{proof}
In $\rho_i(\pi)$ the maximal blocks of consecutive letters from $[i]$ are $\mathrm{rev}(U_h),\ldots,\mathrm{rev}(U_1)$, separated by the same blocks $A_0,\ldots,A_h$. If we apply $\rho_i$ to $\rho_i(\pi)$, we obtain
\[
\rho_i[\rho_i(\pi)]=A_0\,\mathrm{rev}^2(U_1)\,A_1\,\mathrm{rev}^2(U_2)\cdots\mathrm{rev}^2(U_h)\,A_h,
\]
which is exactly the permutation $\pi$. Thus, $\rho_i$ is an involution on $\mathfrak{S}_n$.
With both ends $+\infty$, the reversal $\mathrm{rev}$ preserves the $\Pin$ and $\Vale$ on words. Thus, by the construction of the block reversal,  $\rho_i$ preserves $\Pin$ and $\Vale$.

It remains to show that the block reversals commute. Since $\rho_n$ reverses the whole word, assuming   $\pi^{(j)}=A_0U_1A_1\ldots U_hA_h$, we have
\[
\rho_n\rho_j(\pi)=\mathrm{rev}\bigl(\rho_j(\pi)\bigr)=\mathrm{rev}(A_h)\,U_1\,\mathrm{rev}(A_{h-1})\,U_2\cdots U_h\,\mathrm{rev}(A_0)=\rho_j\rho_n(\pi),
\]
so $\rho_n$ commutes with every $\rho_j$. For $i<j<n$, the $U$-blocks in $\pi^{(i)}$ are contained in the blocks $U_s$, and applying $\rho_i$ to $\pi$ replaces each $U_s$ by a block $U'_s$ of letters from $\{1,\ldots,j\}$. Thus,    $\rho_i(\pi)^{(j)}=A_0U'_1A_1\cdots U'_hA_h$. Therefore
\[
\rho_i\rho_n\rho_j(\pi)=\mathrm{rev}(A_h)\,U'_1\,\mathrm{rev}(A_{h-1})\cdots U'_h\,\mathrm{rev}(A_0)=\rho_n\rho_j\rho_i(\pi).
\]
Since $\rho_i\rho_n=\rho_n\rho_i$, the left-hand side is also $\rho_n\rho_i\rho_j(\pi)$; as $\pi$ is arbitrary, we get 
$$\rho_n\rho_i\rho_j=\rho_n\rho_j\rho_i$$ as maps on $\mathfrak{S}_n$. Composing both sides on the left with $\rho_n$ and using $\rho_n^2=\mathrm{id}$, we obtain $\rho_i\rho_j=\rho_j\rho_i$.
\end{proof}

For two sets $X$ and $Y$, let $X\triangle Y=(X\setminus Y)\cup(Y\setminus X)$ denote their \tdef{symmetric difference}. We use the convention $[0]=\emptyset$. For $\pi\in\mathfrak{S}_n$ and $k\in[n-1]$, let $e_k(\pi)=k$ if $k$ and $k+1$ occur in opposite orders in $\pi$ and $\rho_k(\pi)$, and let $e_k(\pi)=k+1$ otherwise. For each $j\in[n]$, set
\[
E_j(\pi):=\{k\in[n-1]:e_k(\pi)=j\}.
\]
Note that $E_j(\pi)\subseteq\{j-1,j\}$ and that $E_1(\pi)=\emptyset$ since $\rho_1$ is the identity.

\begin{lemma}\label{lem:rho-des}
For every $\pi\in\mathfrak{S}_n$ and $i\in[n]$, we have
\begin{equation}\label{sym:dif}
\Des(\rho_i(\pi)^{-1})\triangle\Des(\pi^{-1})
=\bigcup_{j=1}^{i} E_j(\pi)
=\begin{cases}
[i],   & i<n \text{ and } e_i(\pi)=i,\\
[i-1], & i<n \text{ and } e_i(\pi)=i+1,\\
[n-1], & i=n.
\end{cases}
\end{equation}
Moreover, $e_k(\rho_i(\pi))=e_k(\pi)$ for every $k\in[n-1]$.
\end{lemma}

\begin{proof}
Fix $k\in[n-1]$. The index $k$ belongs to the symmetric difference in~\eqref{sym:dif}  if and only if $\rho_i$ reverses the relative order of $k$ and $k+1$. By the definition of block reversal, this always happens when $k<i$ and never happens when $k>i$. When $k=i$, it happens precisely when $e_i(\pi)=i$, by definition. Since $e_j(\pi)\in\{j,j+1\}$ for $j\ne n$, $j$ lies in either  $E_j(\pi)$ or $E_{j+1}(\pi)$, both equalities in~\eqref{sym:dif} then follow.

It remains to show $e_k(\rho_i(\pi))=e_k(\pi)$.  By Lemma~\ref{lem:rho}, applying $\rho_i$ to $\pi$ and $\rho_k(\pi)$ gives $\rho_i(\pi)$ and $\rho_k(\rho_i(\pi))$, respectively.  If $i<k$, the relative order of $k$ and $k+1$ in $\pi$ and $\rho_k(\pi)$ are both preserved after applying $\rho_i$. If $i>k$, the relative order of $k$ and $k+1$ in $\pi$ and $\rho_k(\pi)$ are both reversed after applying $\rho_i$. If $i=k$, the two words $\pi$ and $\rho_k(\pi)$ are interchanged after applying $\rho_i$. In each case, we get $e_k(\rho_i(\pi))=e_k(\pi)$. This completes the proof of the lemma.
\end{proof}

For $1\le i<n$, let $\phi_i:=\rho_i\rho_{i+1}$. 
The operation $\phi_i$ has the following feature. 

\begin{lemma}\label{lem:phi}
For $1\le i<n$, we have
\begin{equation}\label{eq:phi}
\Des(\phi_i(\pi)^{-1})=\Des(\pi^{-1})\,\triangle\,E_{i+1}(\pi).
\end{equation}
Moreover, the maps $\phi_i$ on $\mathfrak{S}_n$ are commuting involutions  preserving $\Pin$ and $\Vale$.
\end{lemma}
\begin{proof}
By Lemma~\ref{lem:rho-des}, we have 
\begin{equation}\label{eq:sy1}
\Des(\rho_{i+1}(\pi)^{-1})\triangle\Des(\pi^{-1})
=\bigcup_{j=1}^{i+1} E_j(\pi)\quad{and}
\end{equation}
\begin{equation}\label{eq:sy2}
\Des(\phi_i(\pi)^{-1})\triangle\Des(\rho_{i+1}(\pi)^{-1})
=\bigcup_{j=1}^{i} E_j(\rho_{i+1}(\pi))=\bigcup_{j=1}^{i} E_j(\pi).
\end{equation}
 Since the sets $E_j(\pi)$ are disjoint, combining~\eqref{eq:sy1} and~\eqref{eq:sy2} yields~\eqref{eq:phi}. 
By Lemma~\ref{lem:rho}, the maps $\phi_i$ are commuting involutions preserving $\Pin$ and $\Vale$.
\end{proof}

\begin{lemma}\label{lem:two}
For every $\pi\in\mathfrak{S}_n$ and $j\in[n]$, if $E_j(\pi)=\{j-1,j\}$, then $\Des(\pi^{-1})$ contains exactly one of the indices $j-1$ and $j$.
\end{lemma}

\begin{proof}
The hypothesis $E_j(\pi)=\{j-1,j\}$ gives $e_{j-1}(\pi)=e_j(\pi)=j$. Thus $\rho_{j-1}$ preserves the relative order of $j-1$ and $j$, whereas $\rho_j$ reverses that of $j$ and $j+1$.

Suppose that $j$ lies between $j-1$ and $j+1$ in $\pi$. Since $\rho_n$ reverses the whole word and preserves $E_j$ by Lemma~\ref{lem:rho-des}, we may assume that $j-1,j,j+1$ occur in this order.
For $i\in\{j-1,j\}$, let $L_i$ and $R_i$ denote the numbers of $U$-blocks of $\pi^{(i)}$ lying strictly to the left of $i$ and lying to the right of $i+1$, respectively. Since $i+1$ lies in an $A$-block and $\rho_i$ reverses the order of the $U$-blocks,  we have
\begin{equation}\label{critial}
  i \text{ precedes } i+1 \text{ in } \rho_i(\pi)
  \quad\Longleftrightarrow\quad L_i\ge R_i.
\end{equation}

Passing from $\pi^{(j-1)}$ to $\pi^{(j)}$ adds only the letter $j$ to the $U$-blocks. Since $j$ follows $j-1$, every $U$-block strictly to the left of $j-1$ remains a separate block to the left of $j$. Hence $L_j\ge L_{j-1}$. Since $j$ precedes $j+1$, the $U$-blocks to the right of $j+1$ are unchanged and were all counted by $R_{j-1}$. Hence $R_j\le R_{j-1}$.
Since $\rho_{j-1}$ keeps $j-1$ to the left of $j$, the criterion~\eqref{critial} gives $L_{j-1}\ge R_{j-1}$. Thus,
\[
  L_j\ge L_{j-1}\ge R_{j-1}\ge R_j.
\]
Hence $\rho_j$ also preserves the order of $j$ and $j+1$ by~\eqref{critial}, contrary to $e_j(\pi)=j$.
This proves that $j$ cannot lie between $j-1$ and $j+1$ in $\pi$.
\end{proof}

For  $\pi\in\mathfrak{S}_n$ and $i\in[n-1]$, let
\[
\psi_i(\pi):=\begin{cases}
\phi_i(\pi), & \text{if } |E_{i+1}(\pi)|=1,\\
\pi, & \text{otherwise}.
\end{cases}
\]
By the last assertion of Lemma~\ref{lem:rho-des}, we have $E_{j}(\pi)=E_j(\phi_i(\pi))$ for any $j$.  So the condition $|E_{i+1}(\pi)|=1$ is unchanged after applying $\phi_i$. It follows that each $\psi_i$ is an involution of $\mathfrak{S}_n$, and the maps $\psi_1,\ldots,\psi_{n-1}$ commute by Lemma~\ref{lem:phi}. For $S\subseteq[n-1]$ we can therefore define the function $\psi_S:\mathfrak{S}_n\to\mathfrak{S}_n$ by
\[
\psi_S(\pi)=\biggl(\prod_{i\in S}\psi_i\biggr)(\pi),
\]
and the group $(\mathbb{Z}/2\mathbb{Z})^{n-1}$ acts on $\mathfrak{S}_n$ via the functions $\psi_S$. We call this action the \tdef{block-reversal action} on $\mathfrak{S}_n$.

We are ready for the proof of Theorem~\ref{thm:pin}. 
\begin{proof}[{\bf Proof of Theorem~\ref{thm:pin}}]
Since the maps $\psi_i$ preserve $\Pin$ and $\Vale$, the permutations $\pi$ with $\Pin(\pi)=S$ and $\Vale(\pi)=T$ form a union of orbits. Fix one such orbit $\mathcal O$. By Lemma~\ref{lem:rho-des}, the sets $E_j(\pi)$ are constant on $\mathcal O$, so we write $E_j$ for $E_j(\pi)$.

Let $k$ be the number of two-element sets in $\{E_j\}_{j\in[n]}$. By Lemma~\ref{lem:two}, each of these sets contributes exactly one inverse descent to every member of $\mathcal O$. The remaining $n-1-2k$ indices from $[n-1]$ lie in singleton sets in $\{E_j\}_{j\in[n]}$.
For each singleton $E_j=\{r\}$, we have $j\ge 2$ since $E_1=\emptyset$. By \eqref{eq:phi}, the involution $\psi_{j-1}$ adds $r$ to the inverse descent set or removes it, leaving all other inverse descents unchanged. All remaining generators $\psi_i$ with $|E_{i+1}|\neq1$ act trivially on $\mathcal O$. Since the involutions commute, every member of $\mathcal O$ can be obtained from any fixed member by applying a subset of the $n-1-2k$ involutions corresponding to singletons. Distinct subsets give distinct inverse descent sets, since each of these involutions changes a different index.

Thus there is a unique $\pi_{\min}\in\mathcal O$ whose inverse descent set meets no singleton $E_j$. It has $k$ inverse descents, and applying the involutions corresponding to any $b$ singletons to $\pi_{\min}$ gives a permutation with $k+b$ inverse descents. Hence
\[
\sum_{\sigma\in\mathcal O} t^{\ides(\sigma)}
=t^{k}(1+t)^{n-1-2k}.
\]
Summing over the orbits gives \eqref{eq:pin} with $\hat\gamma_{n,S,T,k}$ counts the orbit minima 
$\pi_{\min}$ with $k$ inverse descents, $\Pin(\pi_{\min})=S$ and $\Vale(\pi_{\min})=T$.

It remains to characterize these minima in terms of block peaks. Fix $\pi\in\mathcal O$ and $i\in[n-1]$. Suppose first that $i$ precedes $i+1$ in $\pi$. Let $L_i$ and $R_i$ be the numbers of $U$-blocks of $\pi^{(i)}$ lying  strictly to the left of $i$ and lying  to the right of $i+1$, respectively. In $\rho_i(\pi)$, the block containing $i$ is the $(L_i+1)$st from the right, and exactly $R_i$ blocks still lie to the right of $i+1$. Thus $\rho_i$ reverses the order of $i$ and $i+1$ precisely when $L_i<R_i$, that is, when $i\succ_\pi i+1$. If $i+1$ precedes $i$, the same argument applies with left and right interchanged. It follows that
\[
e_i(\pi)=i \iff i\succ_\pi i+1,
\qquad
e_i(\pi)=i+1 \iff i\prec_\pi i+1.
\]
Consequently, for $2\le j\le n-1$,
\[
j\text{ is a block peak of }\pi
\iff e_{j-1}(\pi)=e_j(\pi)=j
\iff E_j=\{j-1,j\}.
\]

Now let $i$ be an inverse descent of $\pi$. Exactly one of $E_i$ and $E_{i+1}$ contains $i$. Moreover, if either set has two elements, it must contain $i$. Hence the two sets cannot both have two elements. It follows that $i$ belongs to a two-element set if and only if exactly one of $i$ and $i+1$ is a block peak. Since $\pi=\pi_{\min}$ precisely when every inverse descent belongs to a two-element set, this proves the interpretation of $\hat\gamma_{n,S,T,r}$ stated in Theorem~\ref{thm:pin}.
\end{proof}

\section{A group action fixing  the positions of peaks}
\label{SW:action}
This section is devoted to a combinatorial proof of Theorem~\ref{thm:main} via the 
Sagan--Worley correspondence~\cite{sagan,worley} between permutations and a pair of shifted tableaux of common shape, and a simple group action on these tableaux.

\subsection{The Sagan--Worley correspondence}\label{sec:SW}
First we review the Sagan--Worley correspondence between permutations and a pair of shifted tableaux of common shape.

A \tdef{partition} of $n$, written  $\lambda\vdash n$, is a weakly decreasing sequence $\lambda=(\lambda_1,\ldots,\lambda_\ell)$ of positive integers with sum $n$. Its \emph{length} is $\ell(\lambda)=\ell$, and it is called \tdef{strict} if $\lambda_1>\cdots>\lambda_\ell$. The Young diagram of $\lambda$ has cells $(a,b)$ with $1\le a\le\ell$ and $1\le b\le\lambda_a$; rows are numbered from top to bottom and columns from left to right. For a strict partition $\lambda$,  the \tdef{shifted diagram} of shape $\lambda$ is obtained from the Young diagram of $\lambda$ by moving row $a$ to the right by $a-1$ cells, so that its cells are
\[
\{(a,b)\mid 1\le a\le\ell,\ a\le b\le a+\lambda_a-1\}.
\]
The cells $(a,a)$ are called \tdef{diagonal}, and the cells $(a,b)$ with $a<b$ \emph{off-diagonal}. Since $\lambda_a\ge\lambda_{a+1}+1$ for $a<\ell$, the right endpoints $a+\lambda_a-1$ of the rows decrease weakly from top to bottom.

A \tdef{standard shifted tableau} of shape $\lambda$ fills the shifted diagram with the labels $1,\ldots,n$, each used once, in increasing order along rows and down columns. A \tdef{marked standard shifted tableau} is a standard shifted tableau in which some off-diagonal labels carry a star (diagonal labels are always unstarred). We write $j^\ast$ for a starred label $j$. For a marked standard shifted tableau $Q$, erasing all the stars gives a standard shifted tableau, called the \tdef{unmarked tableau} of $Q$. For a standard shifted tableau $U$, a \tdef{marking} of $U$ is a marked standard shifted tableau with the same shape and the same entries as $U$.

Let $T$ be a standard shifted tableau of shape $\lambda\vdash n$. An index $i\in[n-1]$ is a \tdef{descent} of $T$ if the label $i+1$ lies in a strictly lower row than $i$, and $\Des(T)$ denotes the set of descents of $T$, with $\des(T)=|\Des(T)|$. For a marked standard shifted tableau $Q$, the descent rule also depends on which labels are starred. We say that $i\in[n-1]$ is a \tdef{marked descent} of $Q$, and write $i\in\Des(Q)$, if either
\begin{enumerate}
\item[(i)] the label $(i+1)^\ast$ lies weakly above the label $i$ or $i^\ast$, or
\item[(ii)] the label $i$ is unstarred and the label $i+1$ or $(i+1)^\ast$ lies strictly below the label $i$.
\end{enumerate}
For an unmarked tableau only alternative (ii) can occur, so the two notions of descent agree. Finally, the \tdef{peak set of a standard shifted tableau} is
\[
\Peak(T)=\{i\mid 2\le i\le n-1,\ i-1\notin\Des(T),\ i\in\Des(T)\},
\]
and $\pk(T)=|\Peak(T)|$, in accordance with the definition of peaks for permutations.

\medskip
Let $\pi\in\mathfrak{S}_n$ be a permutation. Let $\mathcal{T}_n$ be the set of all pairs $(P,Q)$, where $P$ is a standard shifted tableau, $Q$ is a marked standard shifted tableau,   and both have the same strict  shape with n cells.  The Sagan–Worley correspondence~\cite{sagan,worley} (see also~\cite{jl}) is the following shifted insertion algorithm $\SW: \pi\mapsto (P,Q)$, which establishes a bijection between $\mathfrak{S}_n$ and $\mathcal{T}_n$.

\begin{figure}
\centering
\small
\setlength{\tabcolsep}{8pt}
\renewcommand{\arraystretch}{1.6}
\begin{tabular}{c|c|l|l}
\hline
$j$ & $\pi_j$ & $P_j$ & $Q_j$ \\
\hline
1 & 6 & \dtabs{{6}} & \dtabs{{1}} \\
2 & 4 & \dtabs{{4,6}} & \dtabs{{1,2^\ast}} \\
3 & 9 & \dtabs{{4,6,9}} & \dtabs{{1,2^\ast,3}} \\
4 & 2 & \dtabs{{2,4,6,9}} & \dtabs{{1,2^\ast,3,4^\ast}} \\
5 & 5 & \dtabs{{2,4,5,9},{6}} & \dtabs{{1,2^\ast,3,4^\ast},{5}} \\
6 & 7 & \dtabs{{2,4,5,7},{6,9}} & \dtabs{{1,2^\ast,3,4^\ast},{5,6}} \\
7 & 8 & \dtabs{{2,4,5,7,8},{6,9}} & \dtabs{{1,2^\ast,3,4^\ast,7},{5,6}} \\
8 & 3 & \dtabs{{2,3,5,7,8},{4,6,9}} & \dtabs{{1,2^\ast,3,4^\ast,7},{5,6,8^\ast}} \\
9 & 1 & \dtabs{{1,2,3,5,7,8},{4,6,9}} & \dtabs{{1,2^\ast,3,4^\ast,7,9^\ast},{5,6,8^\ast}} \\
\end{tabular}
\caption{Sagan–Worley insertion of $\pi=649257831$.}\label{tab:insertion}
\end{figure}

\noindent\textbf{The Sagan–Worley insertion algorithm}.
\begin{enumerate}
\item[(1)] {\bf Initialization.} Set $P_0=Q_0=\emptyset$ and $j=1$.
\item[(2)] Insert $\pi_j$ into the first row of $P_{j-1}$: replace the smallest entry that is larger than $\pi_j$ by $\pi_j$, let $x$ be the entry that is replaced and go to step (3). If no entry of the row is larger than $\pi_j$, append $\pi_j$ at the end of the row and go to step (4).
\item[(3)] We distinguish two cases:
\begin{itemize}
\item[(3a)] If the cell that contained $x$ is not a diagonal cell, insert $x$ into the next row by the rule of step (2), and return to step (3) with the entry that is bumped out.
\item[(3b)] If the cell that contained $x$ is a diagonal cell $(r,r)$, insert $x$ into the next column $r+1$: replace the topmost entry of that column that is  larger than $x$ by $x$, carry the replaced entry to the next column and repeat; if no entry of the column is larger than $x$, append $x$ at the bottom of the column and go to step (4).
\end{itemize}
\item[(4)] The insertion creates exactly one new cell and the resulting tableaux is $P_j$. Append a new cell at the same position to $Q_{j-1}$: assign label $j$ if step (3b) was never used, and \(j^\ast\) otherwise. The resulting tableaux is $Q_j$. If $j<n$, increase $j$ by one and return to step (2).
\end{enumerate}
Finally,  let $\SW(\pi):=(P_n,Q_n)=(P,Q)$. 
Here $P$ is the insertion shifted tableau, while  $Q$ is the recording shifted tableau, in which a star records that a column insertion step was used. See Fig.~\ref{tab:insertion} for an example of the Sagan–Worley insertion algorithm.

\medskip
The following  property of the  Sagan–Worley bijection $\SW$ was proved in~\cite[Lemma 3.1]{jl}.

\begin{lemma}[Jing and Li]\label{thm:SW}
For any $\pi\in\mathfrak{S}_n$, if $\SW(\pi)=(P,Q)$, then
\begin{equation}\label{eq:identities}
\Des(Q)=\Des(\pi)
\qquad\text{and}\qquad
\Peak(P)=\Peak(\pi^{-1}).
\end{equation}
\end{lemma}

\begin{example}\label{ex:insertion}
For $\pi=649257831\in\mathfrak{S}_9$, Fig.~\ref{tab:insertion} shows that the final pair is
\begin{equation}\label{eq:pair}
P=\dtabs{{1,2,3,5,7,8},{4,6,9}},
\qquad
Q=\dtabs{{1,2^\ast,3,4^\ast,7,9^\ast},{5,6,8^\ast}}.
\end{equation}
One can verify that 
$$\Des(Q)=\{1,3,7,8\}=\Des(\pi)\quad\text{and}\quad \Peak(P)=\{3,5,8\}=\Peak(\pi^{-1}),
$$
as Lemma~\ref{thm:SW} predicts.
\end{example}

\subsection{A group action on  shifted tableaux} 
\label{sec:action}
Let $P$ and $U$ be two  standard shifted tableaux of common strict shape with $n$ cells.  Let $\mathcal{M}(U)$ be the set of all markings of $U$. Let 
$$
\mathfrak{S}(P,U):=\{\pi\in\Ss_n: \SW(\pi^{-1})=(P,Q), Q\in\M(U)\}. 
$$
The following lemma is a direct consequence of  Lemma~\ref{thm:SW}.
\begin{lemma}\label{lem:SPU}
The map $Q\mapsto \pi:=(\SW^{-1}(P,Q))^{-1}$ is a bijection between $\mathcal{M}(U)$ and $\mathfrak{S}(P,U)$ such that 
\[
\Des(Q)=\Des(\pi^{-1})\quad\text{and}\quad
\Peak(P)=\Peak(\pi).
\]
\end{lemma}

With the conventions $0\in\Des(U)$ and $n\notin\Des(U)$, a  label $j\in[n]$ of $U$ is called
\begin{itemize}
\item  a \tdef{peak}  if $j-1\notin\Des(U)$ and $j\in\Des(U)$;
\item a \tdef{valley}  if $j-1\in\Des(U)$ and $j\notin\Des(U)$;
\item a \tdef{double ascent}  if $j-1\notin\Des(U)$ and $j\notin\Des(U)$; 
\item a \tdef{double descent}  if $j-1\in\Des(U)$ and $j\in\Des(U)$.
\end{itemize} 
Note that the peaks of $U$ are the elements of $\Peak(U)$, in accordance with the peak set of a standard shifted tableau.  Let  $F(U)$ the set of labels of $U$ that are a double ascent or a double descent. By the conventions at the boundary, the number of valleys of $U$ is always one more than that of peaks. It follows that
\begin{equation}\label{FU:eq}
|F(U)|=n-1-2\pk(U). 
\end{equation} 

\begin{lemma}\label{lem:count}
Every diagonal label of $U$ is a valley.
\end{lemma}

\begin{proof}
Suppose that $j=U(a,a)$. For a cell $(b,c)$ of a lower row we have $c\ge b>a$, and since $U$ is of strict shape the cell $(a,c)$ belongs to the diagram as well. Moreover, 
\[
U(a,a)<U(a,c)<U(b,c).
\]
Hence every entry below $j$ is at least $j+2$, so $j+1$ is not below $j$ and $j-1$, when present, is not below $j$ either. Moreover $j$ is the first entry of its row and every other entry of that row is larger than $j$, so $j-1$ cannot lie in the same row and therefore lies strictly above $j$. Thus $j\notin\Des(U)$ and $j-1\in\Des(U)$, and $j$ is a valley. The conventions at the boundary give the same conclusion for $j=1$ and $j=n$.
\end{proof}

\begin{definition}\label{def:phi}
Let $Q\in\M(U)$  and let $j\in[n]$.
If $j\in F(U)$, let $\varphi_j(Q)$ be the marking of $U$ obtained from $Q$ by replacing $j$ with $j^\ast$ or $j^\ast$ with $j$, whichever applies. If $j\notin F(U)$, let $\varphi_j(Q)=Q$. Since every label of $F(U)$ is off-diagonal by Lemma~\ref{lem:count}, $\varphi_j(Q)$ is a legal marking of $U$. 
\end{definition}

The map $\varphi_j: \M(U)\rightarrow\M(U)$ satisfies the following properties.
\begin{lemma}\label{lem:flip}
Let $Q\in\M(U)$  and let $j\in[n]$.
\begin{enumerate}
\item[(i)] If $j$ is a peak or a valley of $U$, then $\varphi_j(Q)=Q$ and $\des(\varphi_j(Q))=\des(Q)$.
\item[(ii)] If $j$ is a double ascent of $U$, then $\des(\varphi_j(Q))=\des(Q)+1$ when $j$ is unstarred in $Q$, and $\des(\varphi_j(Q))=\des(Q)-1$ when $j$ is starred in $Q$.
\item[(iii)] If $j$ is a double descent of $U$, then $\des(\varphi_j(Q))=\des(Q)+1$ when $j$ is starred in $Q$, and $\des(\varphi_j(Q))=\des(Q)-1$ when $j$ is unstarred in $Q$.
\end{enumerate}
\end{lemma}

\begin{proof}
Part (i) is immediate from the definition of $\varphi_j$, since a peak or a valley of $U$ does not belong to $F(U)$.

 For the remaining two parts recall the marked descent rule of Section~\ref{sec:SW}: if $i\in\Des(U)$, then $i$ is a marked descent of $Q$ precisely when $i$ is unstarred; if $i\notin\Des(U)$, then $i$ is a marked descent of $Q$ precisely when $i+1$ is starred. Hence adding a star to $j$ can affect only the comparisons involving $j$, namely those at $j-1$ and at $j$.

Suppose first that $j$ is a double ascent. Since $j-1\notin\Des(U)$, adding a star to $j$ creates a descent at $j-1$. If $j<n$, then $j\notin\Des(U)$, so the descent at $j$ is determined by the marking of $j+1$ and is unaffected; if $j=n$, the only comparison involving $j$ is the one at $n-1$. Thus adding a star to a double ascent increases $\des(Q)$ by one.

Now suppose that $j$ is a double descent. Since $j\in\Des(U)$, adding a star to $j$ removes the descent at $j$; since $j-1\in\Des(U)$, the descent at $j-1$ is determined by the marking of $j-1$ and is unaffected. Thus adding a star to a double descent decreases $\des(Q)$ by one. In both cases removing the star from $j$ reverses the effect, since it restores the marking from which we started.
\end{proof}

Each $\varphi_j$ is its own inverse, since toggling a star twice restores the marking. For $i\ne j$ the two maps $\varphi_i$ and $\varphi_j$ change the stars on different labels, so they commute.
Thus for any $Q\in\M(U)$ and  $S\subseteq[n]$, we can define the function $\varphi_S:\M(U)\to\M(U)$ by
\[
\varphi_S(Q):=\biggr(\prod_{j\in S}\varphi_j\biggl)(Q).
\]
The group $(\mathbb{Z}/2\mathbb{Z})^{n}$ acts on $\M(U)$ via the functions $\varphi_S$, $S\subseteq [n]$. We call this action  the \tdef{star-toggling action} on $\M(U)$.

We are now in a position to finish the proof of Theorem~\ref{thm:main}. 
\begin{proof}[{\bf Proof of Theorem~\ref{thm:main}.}]
The star-toggling action partitions $\M(U)$ into disjoint orbits. Let  $\mathcal{O}(Q)$ denote the orbit of $Q$ under the star-toggling action. 
By Lemma~\ref{lem:flip}, there exists a unique marked standard shifted tableau in $\mathcal{O}(Q)$, denoted $\tilde Q$, with minimal marked descents: every double ascent of $U$ is unstarred and every double descent of $U$ is starred in $\tilde Q$.  
 It then follows from Lemma~\ref{lem:flip} and Eq.~\eqref{FU:eq} that 
\begin{equation}\label{eq:actionQ}
\sum_{Q\in\mathcal{O}(\tilde Q)} t^{\des(Q)}=t^{\des(\tilde Q)}(1+t)^{n-1-2\pk(U)}=t^{\pk(U)}(1+t)^{n-1-2\pk(U)},
\end{equation}
where the second equality is a consequence of the claim  that $\des(\tilde Q)=\pk(U)$.

To prove this claim, recall the  marked descent rule: if $i\in\Des(U)$, then $i$ is a marked descent of $\tilde Q$ precisely when $i$ is unstarred; if $i\notin\Des(U)$, then $i$ is a marked descent of $\tilde Q$ precisely when $i+1$ is starred. 
Since the double descents of $U$ are starred and the double ascents of $U$ are unstarred in $\tilde Q$, the descents of $\tilde Q$ come only from the peaks of $U$: a peak $j$ of $U$ contributes the marked descent $j$ to  $\tilde Q$ when $j$ is unstarred and the marked descent  $j-1$ to $\tilde Q$ when $j$ is starred, and distinct peaks contribute distinct marked descents. This proves $\des(\tilde Q)=\pk(U)$, as desired. 

If we denote $\h(U)$ the number of diagonal labels in $U$, then the star-toggling action partitions $\M(U)$ into exactly $2^{2\pk(U)+1- \h(U)}$ disjoint orbits. Using~\eqref{eq:actionQ} and summing over all orbits of $\M(U)$ gives 
\begin{equation}\label{eq:actionQM}
\sum_{Q\in\M(U)} t^{\des(Q)}=2^{2\pk(U)+1- \h(U)}t^{\pk(U)}(1+t)^{n-1-2\pk(U)}.
\end{equation}
In view of Lemma~\ref{lem:SPU}, the above identity is equivalent to 
\begin{equation}\label{eq:actionQM}
\sum_{\pi\in\mathfrak{S}(P,U)} t^{\ides(\pi)}=2^{2\pk(U)+1- \h(U)}t^{\pk(U)}(1+t)^{n-1-2\pk(U)}.
\end{equation}
If $\widetilde\T_n$ denotes the set of all pairs of standard shifted tableaux $(P,U)$ of the same strict shape with $n$ cells, then 
summing~\eqref{eq:actionQM} over  $(P,U)\in\widetilde\T_n$   with $\Peak(P)=I$ gives 
\begin{equation}
\widetilde A^{\ides}_{n,I}(t)=\sum_{(P,U)\in\widetilde\T_n\atop \Peak(P)=I }2^{2\pk(U)+1- \h(U)}t^{\pk(U)}(1+t)^{n-1-2\pk(U)}.
\end{equation}
Equivalently, 
$$
\widetilde A^{\ides}_{n,I}(t)=\sum_{k=0}^{\lfloor (n-1)/2\rfloor}\tilde\gamma_{n,I,k}t^{k}(1+t)^{n-1-2k},
$$
where 
\begin{equation}
\tilde\gamma_{n,I,k}=\sum_{(P,U)\in\widetilde\T_n\atop \Peak(P)=I, \pk(U)=k}2^{2k+1- \h(U)}. 
\end{equation}
This completes the proof  of Theorem~\ref{thm:main}. 
\end{proof}

\section*{Acknowledgement} 
The authors used GPT‑6.2 Astra to assist in developing the two group actions: the block-reversal action and the star-toggling action.
This work was supported by the National  Science Foundation of China (grants 12322115 \& 12271301)
and the Fundamental Research Funds for the Central Universities.

\end{document}